\documentclass[11pt,leqno]{amsart}

\usepackage[T1]{fontenc}
\usepackage{lmodern,amssymb}
\usepackage{microtype}
\usepackage[margin=1in]{geometry}
\usepackage{etoolbox}
\allowdisplaybreaks[2]
\usepackage[colorlinks=true,linkcolor=blue,citecolor=red,urlcolor=blue,linktoc=all]{hyperref}
\usepackage[noabbrev]{cleveref}
\hypersetup{
  bookmarksdepth=3,
  pdftitle={Approximation of Plurisubharmonic Functions and the Polar Locus of a Big Class},
  pdfauthor={Xiangsen Qin}
}

\makeatletter
\patchcmd{\@maketitle}{\dimen@34\p@}{\dimen@22\p@}{}{}
\patchcmd{\@starttoc}{32\p@\@plus14\p@}{14\p@\@plus3\p@}{}{}
\AtBeginDocument{\def\@textbottom{\vskip\z@\@plus\baselineskip}}
\AtBeginDocument{\check@mathfonts} 
\makeatother

\numberwithin{equation}{section}
\newtheorem{maintheorem}{Theorem}

\newtheorem{theorem}{Theorem}[section]
\newtheorem{lemma}[theorem]{Lemma}

\newtheorem{corollary}[theorem]{Corollary}
\crefname{maintheorem}{Theorem}{Theorems}
\Crefname{maintheorem}{Theorem}{Theorems}
\crefname{theorem}{Theorem}{Theorems}
\crefname{lemma}{Lemma}{Lemmas}
\crefname{corollary}{Corollary}{Corollaries}

\newcommand{\C}{\mathbb C}
\newcommand{\Z}{\mathbb Z}
\newcommand{\Pic}{\operatorname{Pic}}
\newcommand{\R}{\mathbb R}
\newcommand{\PP}{\mathbb P}
\newcommand{\OO}{\mathcal O}
\newcommand{\ddc}{dd^c}
\newcommand{\eps}{\varepsilon}
\newcommand{\nK}{\mathrm{nK}}
\newcommand{\PSH}{\operatorname{PSH}}
\newcommand{\NB}{\operatorname{NB}}
\newcommand{\osc}{\operatorname{osc}}
\AtBeginEnvironment{enumerate}{}
\newtheorem{question}{Question}
\crefname{question}{Question}{Questions}
\Crefname{question}{Question}{Questions}
\crefname{proposition}{Proposition}{Propositions}

\newcommand{\bibdoi}[1]{\href{https://doi.org/#1}{DOI}}
\patchcmd{\thebibliography}{\labelsep .5em}{\labelsep .8em}{}{}
\apptocmd{\thebibliography}{%
  \addtolength{\baselineskip}{-.9pt}%
  \setlength{\itemsep}{.38\baselineskip}%
  \raggedright}{}{}

\title[Approximation and the polar locus]
{Smooth Approximation of \(\omega\)-Plurisubharmonic Functions and the Polar Locus of a Big Class}
\author[X. Qin]{Xiangsen Qin}
\address{Chern Institute of Mathematics and LPMC, Nankai University,
Tianjin 300071, China}
\email{qinxiangsen@nankai.edu.cn}

\begin{document}

\begin{abstract}
We give negative answers to two questions of Eyssidieux, Guedj and Zeriahi by constructing counterexamples on projective manifolds of any dimension \(n\geq 3\).
First, we show that a H\"older continuous $\omega$-plurisubharmonic
function need not be the pointwise limit of a sequence of smooth
$\omega$-plurisubharmonic functions when $\omega$ is a smooth closed
semipositive and big $(1,1)$-form.
Second, we construct a nef and big $(1,1)$-class whose polar locus is not
closed.
\end{abstract}

\maketitle
\tableofcontents

\section{Introduction}

Let $X$ be a connected compact K\"ahler manifold of dimension $n$
and let $\theta$ be a smooth closed real $(1,1)$-form on $X$.
For any open subset $U$ of $X$, we denote by $\PSH(U,\theta)$ the set
of $\theta$-plurisubharmonic ($\theta$-psh) functions on $U$.
For $h\in C^0(X,\R)$, set
\[
 P_\theta h:=\sup\{v\in\PSH(X,\theta):v\le h\},\qquad
 V_\theta:=P_\theta 0 .
\]
Recall that a $(1,1)$-class $\alpha$ is \emph{big} if it contains a
K\"ahler current. For a big class $\alpha$ represented by $\theta$,
following \cite[Definition~2.1]{EGZ15}, we define its \emph{polar locus}
and \emph{non-bounded locus} by
\[
 P(\alpha):=\{V_\theta=-\infty\},\qquad
 \NB(\alpha):=\{x\in X:V_\theta\text{ is not locally bounded at }x\}.
\]
For any compact subset $Z$ of $X$, we set
\[
 \mathcal P_\theta(Z):=\bigcup_{U\supset Z}\PSH(U,\theta),
 \qquad U\text{ open in }X.
\]

This paper is motivated by the following two questions of Eyssidieux,
Guedj and Zeriahi \cite[Questions~41--42]{DGZ}.

\begin{question}\label[question]{q:smooth}
Let $\omega$ be a smooth closed semipositive $(1,1)$-form on $X$
such that $[\omega]$ is big. Is it true that any $u\in\PSH(X,\omega)$ is the
limit of a decreasing sequence of smooth $\omega$-psh functions on $X$?
\end{question}

\begin{question}\label[question]{q:polar}
Is it true that $P(\alpha)=\NB(\alpha)$ for any big $(1,1)$-class $\alpha$?
\end{question}

Recall that the \emph{non-K\"ahler locus} $E_{\nK}(\alpha)$ of a big
$(1,1)$-class $\alpha$ is defined by
\[
 E_{\nK}(\alpha):=\bigcap_{T\in\alpha}\{x\in X:\nu(T,x)>0\},
\]
where $T$ runs over all K\"ahler currents in $\alpha$ and
$\nu(T,x)$ denotes the Lelong number of $T$ at $x$
(see \cite[Definition~3.16]{Bou}).
By \cite[Theorem~3.17\textup{(ii)}]{Bou}, $E_{\nK}(\alpha)$
is a proper analytic subset of $X$.
In particular, if $n\le2$, then $\dim_{\mathbb{C}} E_{\nK}(\alpha)\le1$.

Our first main result concerns \Cref{q:smooth}.

\begin{maintheorem}\label[maintheorem]{thm:main}
Let $\omega$ be a smooth closed semipositive and big $(1,1)$-form on $X$.
Then
\begin{enumerate}
\item \Cref{q:smooth} has an affirmative answer for $(X,\omega)$ if and
only if, for any connected component $Z$ of $E_{\nK}([\omega])$ and any bounded function
$v\in\mathcal P_\omega(Z)$, there exist an open neighborhood $W$ of $Z$ and a
uniformly bounded sequence $v_j\in\PSH(W,\omega)\cap C^\infty(W)$ such
that $v_j\to v$ pointwise on $W$. In particular, the answer is affirmative if $\dim_{\mathbb{C}} E_{\nK}([\omega])\le1$.
\item For any $n\ge3$, there exist a projective manifold $X$ of dimension
$n$, a form $\omega$ as above and a H\"older continuous function
$u\in\PSH(X,\omega)$ which cannot be approximated pointwise by smooth
$\omega$-psh functions on $X$.
\end{enumerate}
\end{maintheorem}

It is known that \Cref{q:smooth} has an affirmative answer for K\"ahler
forms \cite[Theorem~1]{BK} and for pullbacks of K\"ahler forms to resolutions
of compact normal K\"ahler spaces \cite[Theorem~5.5]{CC}. For restrictions
of Hodge forms to projective subvarieties, see \cite[Corollary~C]{CGZ}.
Clearly, part \textup{(ii)} of \Cref{thm:main} gives a negative answer to \Cref{q:smooth}.

As an application of the construction in the proof of
\Cref{thm:main}\textup{(ii)}, we show in \Cref{cor:holder} that for
bounded solutions of \eqref{eq:ma} with $\theta$ a smooth closed
semipositive and big $(1,1)$-form, the H\"older exponent in the analogue
of \cite[(2.1)]{GSS} cannot be chosen independently of $(X,\theta)$,
even for fixed $n\ge3$ and smooth densities $0<f<2$ with respect to
$\theta^n$.

Our second main result concerns \Cref{q:polar}.

\begin{maintheorem}\label[maintheorem]{thm:polar}
Let $\alpha$ be a big $(1,1)$-class on $X$ and let $\theta$
be a smooth representative of $\alpha$.  Then
\begin{enumerate}
\item \Cref{q:polar} has an affirmative answer for $\alpha$ if and only if,
for any connected component $Z$ of $E_{\nK}(\alpha)$ and any $x\in Z$,
\begin{equation}\label{eq:NB}
\big(\exists v\in\mathcal P_\theta(Z):\ v(x)>-\infty\big)
 \ \Longrightarrow\
 \big(\exists w\in\mathcal P_\theta(Z):\ w|_Z\ \text{is bounded near }x\big).
\end{equation}
In particular, if $\dim_{\mathbb{C}} E_{\nK}(\alpha)\le1$, then
$P(\alpha)=\NB(\alpha)$.
\item For any $n\ge3$, there exist a projective manifold $X$ of dimension
$n$ and a nef and big $(1,1)$-class $\alpha$ on $X$ such that $P(\alpha)$
is not closed.
\end{enumerate}
\end{maintheorem}

Note that if $\alpha$ contains a smooth semipositive form, then
$P(\alpha)=\NB(\alpha)=\varnothing$. There also exists a nef and big
$(1,1)$-class $\alpha$ such that $P(\alpha)=\NB(\alpha)\ne\varnothing$
(see \cite[Example~5.4]{BEGZ} and \cite[Introduction]{EGZ15}).
However, for the nef and big class $\alpha$ in
\Cref{thm:polar}\textup{(ii)}, we have $P(\alpha)\ne\NB(\alpha)$
since $\NB(\alpha)$ is closed. This gives a negative answer
to \Cref{q:polar}.

Next, we give two applications of \Cref{thm:polar}\textup{(ii)} and its proof.
First, we give a negative answer to a question of Dang \cite[\S4]{Dang}
on global continuity. In fact, for $\alpha$ as in \Cref{thm:polar}\textup{(ii)}
and any smooth positive volume form of mass $\operatorname{vol}(\alpha)$,
the corresponding Monge--Amp\`ere potential $u$ has minimal singularities
by \cite[Theorems~A and~B]{BEGZ}. Thus $\{e^u=0\}=P(\alpha)$ is not
closed. Hence $e^u$ is not continuous on $X$, and neither is $u$. Second, by modifying the construction in the proof of
\Cref{thm:polar}\textup{(ii)}, we construct a plurisupported
$(1,1)$-class which cannot be represented by any effective $\R$-divisor.
This gives a negative answer to a question of McCleerey
\cite[Remark~4.3]{Mc} (see \Cref{sec:plurisupported}).

\subsection*{Outline of the proofs and organization of the paper}
A key step in the proofs of \Cref{thm:main}\textup{(i)} and
\Cref{thm:polar}\textup{(i)} is \Cref{lem:comparison}, proved by Kiselman's
minimum principle and the three-circles theorem. For a big class
$\alpha=[\theta]$, set $E:=E_{\nK}(\alpha)$. By \eqref{eq:transfer},
the continuity and local boundedness of $V_\theta$ at $x\in E$ can be
checked on $E$.

For each connected component $Z$ of $E$ and any $v\in\mathcal P_\theta(Z)$,
we extend $v|_Z$ to a $\theta$-psh function on $X$. Thus \eqref{eq:NB}
amounts to the local boundedness of $V_\theta|_Z$ at $x$ whenever
$V_\theta(x)>-\infty$. By \eqref{eq:transfer}, \eqref{eq:NB} holds for
all $Z$ and $x\in Z$ if and only if $P(\alpha)=\NB(\alpha)$.

For bounded $v$, the extension coincides with $v$ near $Z$.
Taking $\theta=\omega$, we get the necessity in
\Cref{thm:main}\textup{(i)} by restriction.
For the sufficiency, take smooth $h_j\downarrow u$ for $u\in\PSH(X,\omega)$.
We apply the local assumption to $P_\omega h_j$. By Hartogs' lemma
(see \eqref{eq:hartogs}) and the definition of the envelope, we get
\eqref{eq:tracecondition}. Hence $P_\omega h_j$ is continuous on
$E_{\nK}([\omega])$. By \eqref{eq:transfer} applied to
$V_{\omega+\ddc h_j}=P_\omega h_j-h_j$, $P_\omega h_j$ is continuous on $X$.
We use this continuity in \Cref{lem:ball} to approximate $P_\omega h_j$
uniformly by smooth $\omega$-psh functions. As $P_\omega h_j\downarrow u$,
\eqref{eq:sandwich} gives a decreasing sequence of smooth $\omega$-psh
functions converging to $u$.

When $\dim_{\mathbb C}E_{\nK}([\omega])\le1$, $P_\omega h_j$ is constant
on each connected component of $E_{\nK}([\omega])$. Hence
\eqref{eq:tracecondition} holds and \Cref{q:smooth} has an affirmative answer.
When $\dim_{\mathbb C} E\le1$, we use the Riesz decomposition and
\Cref{lem:comparison} to show that $V_\theta$ is locally bounded wherever
it is finite (see \eqref{eq:riesz}--\eqref{eq:transverse}).
Thus $P(\alpha)=\NB(\alpha)$.

For \Cref{thm:main}\textup{(ii)}, we use a flat line bundle with dense
monodromy and the tangency of a curve to a surface to find two points
$o,p$ such that $v(o)=v(p)$ for any smooth $\omega$-psh function $v$
(see \eqref{eq:equalvalues}). Since the H\"older continuous $\omega$-psh
function $u$ in \Cref{sec:separation} satisfies $u(p)-u(o)=\log 2$,
it cannot be approximated pointwise by smooth $\omega$-psh functions
(see \eqref{eq:pointwise}).

For \Cref{thm:polar}\textup{(ii)}, we use fiberwise translations and
Baire's theorem to find a nef class $[\gamma]$ on a projective surface $S$
such that $\{V_\gamma=-\infty\}$ is a proper dense subset of $S$
(see \Cref{sec:baire}). By \Cref{lem:bundle}, we get a nef and big
class $\alpha$ on a projective bundle over $S$. By \eqref{eq:lift}, $P(\alpha)$
is a proper dense subset of the section $\iota(S)$ and hence is not closed.

After some preliminaries in \Cref{sec:prelim}, we prove part \textup{(i)}
of both theorems in \Cref{sec:approx}. In \Cref{sec:geom,sec:nef}, we prove
\Cref{thm:main}\textup{(ii)} and \Cref{thm:polar}\textup{(ii)}, respectively.

\section{Preliminaries}\label{sec:prelim}

\subsection{Notation and conventions}\label{sec:notation}
Unless otherwise stated, all compact manifolds are connected,
$\alpha=[\theta]$ is big and $\omega$ is as in \Cref{q:smooth}. For an
open set $U$, we write $\PSH(U):=\PSH(U,0)$ and write $K\Subset U$
if $\overline K$ is a compact subset of $U$.

Let $E:=E_{\nK}(\alpha)$. By \cite[Theorem~3.17\textup{(ii)}]{Bou},
we can take a K\"ahler form $\kappa$ on $X$ and a $\theta$-psh function
$\psi\le0$ with analytic singularities such that
\begin{equation}\label{eq:barrier}
 \theta+\ddc\psi\ge\kappa,\qquad \{\psi=-\infty\}=E,\qquad
 \psi\in C^\infty(X\setminus E).
\end{equation}
Let $d$ denote the distance induced by $\kappa$. If $E\ne\varnothing$,
by the \L ojasiewicz inequality applied to the local defining functions
of the singularities of $\psi$, there exist $A\ge1$ and $c>0$ such that
\begin{equation}\label{eq:loja}
             e^{\psi(z)}\ge c\,d(z,E)^A\qquad (z\in X).
\end{equation}
For $E=\varnothing$, we take $A=1$.

For $h\in C^0(X,\R)$, $P_\theta h$ coincides with its upper semicontinuous
regularization since the latter is $\theta$-psh and $\le h$. Moreover,
\begin{equation}\label{eq:minimal}
 V_\theta+\min_X h\le P_\theta h\le V_\theta+\max_X h,\qquad
 P_\theta h=h+V_{\theta+\ddc h}\quad(h\ \text{smooth}).
\end{equation}
Thus by the $\partial\bar\partial$-lemma, $P(\alpha)$ and $\NB(\alpha)$
are independent of the choice of $\theta$. Note that $v\le V_\theta+\sup_X v$
for any $v\in\PSH(X,\theta)$. In particular,
$P(\alpha)=\bigcap_{v\in\PSH(X,\theta)}\{v=-\infty\}$.
Taking $v=\psi$, by \eqref{eq:barrier} we get $\NB(\alpha)\subseteq E$.

Let $\mathcal M_\eps$ be the convolution of $\max$ with the product of
copies of an even smooth probability density supported in $(-\eps,\eps)$. Then
$\max\le\mathcal M_\eps\le\max+\eps$ and $\mathcal M_\eps$ preserves
$\theta$-psh functions. We may omit any term at least $2\eps$ below
the maximum. For entries equal to $-\infty$, we take decreasing limits.

\subsection{Regularization and projective bundles}

To compare nearby values of $V_\theta$, we first estimate its local
regularizations. Let $\{U_i\}$ be a finite covering of $X$ by coordinate
balls $U_i\Subset U_i'$, with a smooth potential $\phi_i$ of $\theta$ on $U_i'$.

\begin{lemma}\label[lemma]{lem:reg}
Let $u:=V_\theta$. For $z\in U_i$ and $\eps>0$ sufficiently small,
we define $u_{i,\eps}$ as follows:
\[
 u_{i,\eps}(z):=\inf_{0<s<\eps}
 \left\{\max_{|\zeta-z|\le s}(u+\phi_i)(\zeta)
               +\eps\log\frac{\eps}{s}\right\}-\phi_i(z).
\]
Then there exists a constant $K\ge2$ independent of $\eps$ such that
\begin{equation}\label{eq:upper}
 u_{i,\eps}\le u+2K^2\eps(1-\psi)\quad\text{on }U_i\setminus E .
\end{equation}
\end{lemma}
\begin{proof}
For $z\in U_i$ and $\operatorname{Re}\tau<\log\eps$, we set:
\[
 F(z,\tau):=\max_{|a|\le1}(u+\phi_i)(z+e^\tau a)
                   +\eps(\log\eps-\operatorname{Re}\tau).
\]
By compactness of $\{|a|\le1\}$, $F$ is an upper semicontinuous
supremum of psh functions, hence psh.
Since $F$ is independent of $\operatorname{Im}\tau$ and $F(z,\tau)\ge u(z)+\phi_i(z)$,
by Kiselman's minimum principle \cite[Theorem~2.2]{Kis}, we have
$u_{i,\eps}+\phi_i=\inf_\tau F(\,\cdot\,,\tau)\in\PSH(U_i)$.

Let $\chi_i\in C_c^\infty(U_i)$, $0\le\chi_i\le1$, be such that
$\max_i\chi_i=1$ on $X$. Here we extend $\chi_i$ by zero outside $U_i$.
We can take $K\ge2$ such that $\ddc\chi_i\ge-K\kappa$ and such that
the $\phi_i$ and coordinate changes are $K$-Lipschitz near
$\overline U_i$ and $\overline U_i\cap\overline U_k$, respectively.

Let $z\in U_i\cap U_k$. We write $|\zeta-z|_i$ for the Euclidean
distance in $U_i'$. For $0<s<\eps$ and $|\zeta-z|_i\le s/K$,
we have $|\zeta-z|_k\le s$. It follows that
$(\phi_i-\phi_k)(\zeta)-(\phi_i-\phi_k)(z)\le s+Ks$.
Taking the maximum over $|\zeta-z|_i\le s/K$ in the definition of
$u_{i,\eps}$, we get
$u_{i,\eps}(z)\le\max_{|\zeta-z|_k\le s}(u+\phi_k)(\zeta)-\phi_k(z)
+(1+K)s+\eps\log(K\eps/s)$. Taking the infimum over $0<s<\eps$ gives
\begin{equation}\label{eq:overlap}
 u_{i,\eps}\le u_{k,\eps}+\eps(1+K+\log K)\le u_{k,\eps}+2K\eps .
\end{equation}
We now put
\[
 U_\eps(z):=\max_{i:\,z\in U_i}\{u_{i,\eps}(z)+2K\eps\chi_i(z)\}.
\]
For $z\in U_i$ near $\partial U_i$, take $k$ with $\chi_k(z)=1$.
Since $\chi_i(z)=0$, by \eqref{eq:overlap} the $i$-th term in the
maximum is bounded above by the $k$-th one. Thus we may omit the
$i$-th term near $\partial U_i$. We claim that
\begin{equation}\label{eq:correct}
 \theta+\ddc U_\eps\ge-2K^2\eps\kappa,\qquad
 \frac{U_\eps+2K^2\eps(\psi-1)}{1+2K^2\eps}\le V_\theta .
\end{equation}
The first inequality follows since $u_{i,\eps}+\phi_i$ is psh and
$\ddc\chi_i\ge-K\kappa$. For the second one, letting $s\uparrow\eps$
in the definition of $u_{i,\eps}$ gives $u_{i,\eps}\le K\eps$ since
$u\le0$. Hence $U_\eps\le3K\eps\le2K^2\eps$. By \eqref{eq:barrier},
the quotient in \eqref{eq:correct} is nonpositive and $\theta$-psh.
Now \eqref{eq:upper} follows from $u_{i,\eps}\le U_\eps$ and $V_\theta=u\le0$.
\end{proof}

We shall use the following lemma in \Cref{sec:geom,sec:nef}.
For a holomorphic vector bundle $V$ on $Y$, let $\PP_Y(V)$ be the
bundle of lines in $V$ and $\OO_{\PP_Y(V)}(1)$ the dual of the tautological
bundle. In a local holomorphic frame $e$ of a line bundle, a metric of
weight $\Phi$ satisfies $\|e\|^2=e^{-\Phi}$ and has curvature $\ddc\Phi$.

\begin{lemma}\label[lemma]{lem:bundle}
Let $Y$ be a projective manifold and $\gamma$ a smooth closed real
$(1,1)$-form on $Y$ with $\PSH(Y,\gamma)\ne\varnothing$.
Set $S_\gamma:=\{V_\gamma=-\infty\}$.
Let $A$ be a Hermitian holomorphic line bundle on $Y$ with curvature
$\kappa_A>0$ such that $\gamma+\kappa_A>0$. Consider the following projective bundle:
\[
  \pi\colon X:=\PP_Y\big(\OO_Y\oplus(A^{-1})^{\oplus r}\big)\to Y,
                       \qquad r\ge1 .
\]
Let $\iota:Y\to X$ be the section given by $\OO_Y$.
Then there is a smooth semipositive form $\tau\in c_1(\OO_X(1))$
such that $\iota^*\tau=0$ and $\tau>0$ on $X\setminus \iota(Y)$.
Moreover, for $\theta:=\pi^*\gamma+2\tau$, $[\theta]$ is big and
\begin{equation}\label{eq:lift}
 V_\theta\circ \iota=V_\gamma,\qquad
 P([\theta])=\iota(S_\gamma).
\end{equation}
If $\gamma$ is semipositive and big, then so is $\theta$, and
$E_{\nK}([\theta])=\iota(E_{\nK}([\gamma]))$.
\end{lemma}
\begin{proof}
Let $e$ be a local holomorphic frame of $A$ with weight $\varphi$.
In the induced frame, write $[w:z]$ for the homogeneous fiber coordinates,
$z=(z_1,\ldots,z_r)$. For a local holomorphic lift $(w,z)$, we use
the following notation:
\[
       \Phi:=\log(|w|^2+e^\varphi|z|^2),\qquad
       \tau:=\ddc\Phi,\qquad
       b:=\log(e^\varphi|z|^2)-\Phi .
\]
Then $\Phi$ is a weight of $\OO_X(1)$ and $b$ is well defined on $X$.
For $y\in Y$, choose $e$ with $\partial\varphi(y)=0$. Then along $\pi^{-1}(y)$,
$\tau$ is the sum of the fiberwise Fubini--Study form and
$\frac{e^\varphi|z|^2}{|w|^2+e^\varphi|z|^2}\pi^*\kappa_A$.
In particular, $\tau+\pi^*\kappa_A$ is an integral K\"ahler form on $X$,
so $X$ is projective. By the choice of $b$, we have
\begin{equation}\label{eq:current}
 \theta+\ddc b=\tau+\pi^*(\gamma+\kappa_A)+\ddc\log|z|^2
                 \ge\tau+\pi^*(\gamma+\kappa_A)>0 .
\end{equation}
It follows that $[\theta]$ is big and $E_{\nK}([\theta])\subseteq\iota(Y)$.
Moreover, $V_\theta\ge b>-\infty$ off $\iota(Y)$.

As $\PSH(Y,\gamma)\ne\varnothing$, the same argument as in
\Cref{sec:notation} gives $V_\gamma\in\PSH(Y,\gamma)$. Since
$V_\gamma\circ\pi$ is $\theta$-psh and nonpositive, we have
$V_\theta\circ\iota\ge V_\gamma\not\equiv-\infty$. On the other hand,
$V_\theta\circ\iota\in\PSH(Y,\gamma)$ by $\iota^*\theta=\gamma$.
Hence $V_\theta\circ\iota=V_\gamma$, which together with
\eqref{eq:current} gives \eqref{eq:lift}.

Assume now that $\gamma$ is semipositive and big. By \eqref{eq:barrier},
if $\iota(y)\notin E_{\nK}([\theta])$, we can take a K\"ahler current
in $[\theta]$ smooth near $\iota(y)$. Its restriction to $Y$ is a
K\"ahler current in $[\gamma]$ smooth near $y$. Conversely, if
$y\notin E_{\nK}([\gamma])$, take a K\"ahler current $T\in[\gamma]$
smooth near $y$ as in \eqref{eq:barrier}. Then $\pi^*T+2\tau$ is a
K\"ahler current smooth near $\iota(y)$ since $\tau$ is positive
on each fiber. Thus $E_{\nK}([\theta])=\iota(E_{\nK}([\gamma]))$.
\end{proof}

\section{Envelopes and approximation}\label{sec:approx}

\subsection{Comparison near the non-K\"ahler locus}

Let $E:=E_{\nK}(\alpha)$ and $u:=V_\theta$. We compare $u(z)$ with $u(a)$
for $a\in E$ and $z$ near $E$. In the proof of the last assertion of
\Cref{thm:polar}\textup{(i)},
we shall need to choose $a$ on a prescribed sphere. For this reason,
we only require $d(z,a)\le C d(z,E)$ for some $C>0$.

\begin{lemma}\label[lemma]{lem:comparison}
Let $z_j,a_j\to x$ with $z_j\notin E$ and
$m:=\liminf_j u(a_j)>-\infty$. If $x\in E$, assume also that
$d(z_j,a_j)/d(z_j,E)$ is bounded. Then for $A,K$ as in
\eqref{eq:loja} and \eqref{eq:upper}, we have
\begin{equation}\label{eq:lower}
 u(x)-\liminf_j u(z_j)\le(1+2AK^2)\big(u(x)-m\big).
\end{equation}
\end{lemma}
\begin{proof}
Since $m\le u(x)$, it suffices to consider the indices with $z_j\ne a_j$.
In a coordinate ball $U_i$ about $x$, normalize $\phi_i(x)=0$ and set $v:=u+\phi_i$.
For any $D>u(x)-m$, by upper semicontinuity, there exists $R>0$ such
that $\max_{|\zeta-x|\le2R}v<m+D$. We use the following notation:
\[
 r_j:=|z_j-a_j|,\qquad L_j:=\log(R/r_j),\qquad
 \eps_j:=D/L_j,\qquad M_j(s):=\max_{|\zeta-z_j|\le s}v(\zeta).
\]
Since $M_j(r_j)\ge v(a_j)$ and $\liminf_j v(a_j)\ge m$, by the choice
of $R$ we get $M_j(R)-M_j(r_j)<D$ for all large $j$. By the three-circles theorem,
$M_j(s)$ is convex in $\log s$. Hence
\begin{equation}\label{eq:slopes}
 M_j(r_j)-M_j(s)\le\frac{M_j(R)-M_j(r_j)}{L_j}\log\frac{r_j}{s}
                 \le\eps_j\log\frac{r_j}{s}\quad (0<s<r_j).
\end{equation}
Since $r_jL_j\to0$, we may assume $r_j<\eps_j$. By \eqref{eq:slopes}
for $s<r_j$ and the monotonicity of $M_j$ for $s\ge r_j$, we have
$M_j(s)+\eps_j\log(\eps_j/s)\ge M_j(r_j)$ for any $0<s<\eps_j$.
Combining this with \eqref{eq:upper}, we get
\begin{equation}\label{eq:twobounds}
 v(a_j)\le u_{i,\eps_j}(z_j)+\phi_i(z_j)
          \le v(z_j)+2K^2\eps_j(1-\psi(z_j)).
\end{equation}
If $x\notin E$, $\psi(z_j)\to\psi(x)$. If $x\in E$, $r_j\le K'd(z_j,E)$
for some $K'>0$, so by \eqref{eq:loja},
$-\psi(z_j)\le AL_j+A\log(K'/R)-\log c$. In both cases,
$\limsup_j\eps_j(1-\psi(z_j))\le AD$. Combining this with
\eqref{eq:twobounds}, we get $\liminf_j u(z_j)\ge m-2AK^2D$.
Letting $D\downarrow u(x)-m$, we obtain \eqref{eq:lower}.
\end{proof}

Taking $a_j=x$ in \Cref{lem:comparison}, we see that $u$ is continuous
at any $x\notin E$. Now let $x\in E$, $z_j\to x$ and $z_j\notin E$.
Choose $a_j\in E$ with $d(z_j,a_j)=d(z_j,E)$ and set $m:=\liminf_j u(a_j)$.
Since $a_j\to x$, we have $m=u(x)$ if $u|_E$ is continuous at $x$, and
$m>-\infty$ if $u|_E$ is bounded near $x$. Thus by \eqref{eq:lower} and
upper semicontinuity (which suffices if $u(x)=-\infty$), we get
\begin{equation}\label{eq:transfer}
 \begin{aligned}
 V_\theta\text{ is continuous at }x
   &\iff V_\theta|_E\text{ is continuous at }x,\\
 V_\theta\text{ is locally bounded at }x
   &\iff V_\theta|_E\text{ is locally bounded at }x .
 \end{aligned}
\end{equation}
Since $E$ has finitely many connected components, we may replace $E$
in \eqref{eq:transfer} by the component $Z$ containing $x$.

\begin{proof}[Proof of the equivalence in \Cref{thm:polar}\textup{(i)}]
Let $Z$ be a connected component of $E$, $W$ a neighborhood of $Z$
and $v\in\PSH(W,\theta)$. To extend $v|_Z$ to $X$, choose an open set $U$
with $Z\subset U\Subset W$ and $\overline U\cap E=Z$.
Set $B:=1+\max\{0,\sup_{\partial U}(v-\psi)\}$
and define $\widetilde v$ as follows:
\[
 \widetilde v:=\max(v,\psi+B)\ \text{on }U,\qquad
 \widetilde v:=\psi+B\ \text{on }X\setminus U .
\]
Since $v<\psi+B$ near $\partial U$, $\widetilde v$ is $\theta$-psh on $X$.
As $\psi|_Z=-\infty$, $\widetilde v=v$ on $Z$. If $v$ is bounded, the
equality holds on a neighborhood of $Z$.

Since $\widetilde v-\sup_X\widetilde v\le V_\theta$ and
$V_\theta\in\mathcal P_\theta(Z)$, the two conditions in \eqref{eq:NB}
are equivalent to $V_\theta(x)>-\infty$ and the local boundedness of
$V_\theta|_Z$ at $x$, respectively. By \eqref{eq:transfer}, \eqref{eq:NB}
fails precisely on $\NB(\alpha)\setminus P(\alpha)$. Hence \eqref{eq:NB}
holds for all $Z$ and $x\in Z$ if and only if $P(\alpha)=\NB(\alpha)$.
\end{proof}

\subsection{Smooth approximation of envelopes}

Let $E:=E_{\nK}([\omega])$ and $u:=P_\omega h$ with $h\in C^\infty(X,\R)$.
Since $\min_X h\le u\le h$ and $u-h=V_{\omega+\ddc h}$, by
\eqref{eq:transfer}, $u$ is continuous on $X$ if and only if $u|_E$
is continuous. For smooth approximation, we have the following lemma.

\begin{lemma}\label[lemma]{lem:ball}
Assume that for any connected component $Z$ of $E$,
\begin{equation}\label{eq:tracecondition}
 u(x)=\sup\{g(x):g\in\mathcal P_\omega(Z)\text{ smooth},\
                   g\le u\text{ on }Z\},\qquad x\in Z .
\end{equation}
Then $u$ is a uniform limit of smooth $\omega$-psh functions on $X$.
\end{lemma}
\begin{proof}
By \eqref{eq:tracecondition}, $u|_Z$ is lower semicontinuous, hence
continuous. Thus $u$ is continuous by \eqref{eq:transfer}. Fix $\eps>0$.
By compactness,
for each $Z$ there exist $g_1,\ldots,g_m$ as in \eqref{eq:tracecondition}
with $\max_j g_j>u-\eps$ on $Z$. On disjoint neighborhoods of the
components, set $g:=\mathcal M_{\eps/2}(g_1,\ldots,g_m)-2\eps$.
Then $g$ is smooth and $\omega$-psh, and $u-3\eps<g<u-\eps$ on some
neighborhood $U$ of $E$.

We next approximate $u$ on $X\setminus E$. For $\theta=\omega$,
take $\kappa,\psi$ as in \eqref{eq:barrier} with
$\psi\le\min_X h$. By \cite[Theorem~1]{BK} and Dini's theorem, for each
$t>0$ there is a smooth $(\omega+t\kappa)$-psh function $q_t$ with $u\le q_t<u+t$.
Set $w_t:=(q_t+t\psi)/(1+t)$. By \eqref{eq:barrier}, we have
\begin{equation}\label{eq:correction}
 w_t\in\PSH(X,\omega),\qquad u-\frac{t}{1+t}(u-\psi)\le w_t\le u+t.
\end{equation}
Thus $w_t$ is smooth on $X\setminus E$ and converges to $u$ locally
uniformly there. If $E=\varnothing$, the proof is complete.

Take $V$ open with $E\subset V\Subset U$. By \eqref{eq:correction},
we may fix $0<t<\eps/4$ such that $w_t>u-\eps/2$ on $X\setminus V$. Set
\[
 b:=\mathcal M_t(w_t,g)\ \text{on }U,\qquad
 b:=w_t\ \text{on }X\setminus\overline V .
\]
On $U\setminus\overline V$, $w_t>u-\eps/2>g+2t$, so the two
definitions agree. Since $w_t|_E=-\infty$, we have $b=g$ near $E$.
Thus $b$ is smooth and $\omega$-psh on $X$ with $u-3\eps<b\le u+2t$.
\end{proof}

\subsection{Decreasing approximation}\label{sec:local}

\begin{proof}[Proof of the equivalence in \Cref{thm:main}\textup{(i)}]
Set $E:=E_{\nK}([\omega])$. The necessity follows from the extension
in the proof of \Cref{thm:polar}\textup{(i)}. In fact, let $Z$ be a
connected component of $E$ and $v\in\mathcal P_\omega(Z)$ bounded.
Then $\widetilde v=v$ on a neighborhood $W$ of $Z$.
Taking smooth $\omega$-psh functions $v_j\downarrow\widetilde v$ on $X$,
we get $v_j|_W\downarrow v$ with $\inf_W v\le v_j|_W\le\max_X v_1$.

Conversely, we verify \eqref{eq:tracecondition} for $u=P_\omega h$,
$h\in C^\infty(X,\R)$. Since $u$ is bounded, for each connected component
$Z$ of $E$ we can take uniformly bounded smooth $\omega$-psh functions
$g_j$ on a neighborhood $W$ of $Z$ such that $g_j\to u$ pointwise on $W$.
Fix $\eps>0$. We show that $g_j-\eps\le u$ on $Z$ for all large $j$.

Choose $U$ open with $Z\subset U\Subset W$ and $\overline U\cap E=Z$.
By \eqref{eq:minimal} and \Cref{lem:comparison}, $u$ is continuous
near $\partial U\subset X\setminus E$. Since $g_j\to u$ in
$L^1_{\rm loc}(W)$ and $u\le h$, by Hartogs' lemma we have, for all large $j$,
\begin{equation}\label{eq:hartogs}
     g_j<h+\eps\quad\text{on }\overline U,\qquad
     g_j<u+\eps\quad\text{on }\partial U .
\end{equation}
Replacing $u$ by $\max(u,g_j-\eps)$ in $U$, we get an $\omega$-psh
function on $X$ bounded above by $h$. By the definition of $P_\omega h$,
we have $g_j-\eps\le u$ on $U$. Since $g_j\to u$ pointwise and $\eps>0$
is arbitrary, \eqref{eq:tracecondition} follows.

For $v\in\PSH(X,\omega)$, take smooth $h_j\downarrow v$. Then $P_\omega h_j\downarrow v$.
By \Cref{lem:ball}, take smooth $\omega$-psh functions $b_j$ with
$|b_j-P_\omega h_j|\le2^{-j-1}$. Setting $v_j:=b_j+3\cdot2^{-j-1}$, we get
\begin{equation}\label{eq:sandwich}
 P_\omega h_j+2^{-j}\le v_j\le P_\omega h_j+2^{1-j},\qquad v_j\downarrow v .
 \qedhere
\end{equation}
\end{proof}

\subsection{When the non-K\"ahler locus has dimension at most one}

\begin{proof}[Proof of the last assertion of \Cref{thm:main}\textup{(i)}]
Set $E:=E_{\nK}([\omega])$. Since $[\omega]$ is nef and big,
by \cite[Theorem~1.1]{CT} we have
\begin{equation}\label{eq:null}
 E_{\nK}([\omega])=\bigcup_{\int_V\omega^{\dim V}=0}V ,
\end{equation}
where $V$ runs over all positive-dimensional irreducible analytic
subvarieties of $X$. As $\dim E\le1$, each $V$ in the union is a curve.
On its normalization $\nu:\widetilde V\to V$, we have $\nu^*\omega=0$
since $\omega\ge0$ and $\int_V\omega=0$. For any smooth $h$,
$(P_\omega h)\circ\nu$ is then subharmonic on $\widetilde V$, hence constant.
Thus $P_\omega h$ is constant on each connected component $Z$ of $E$.
Taking this constant for $g$, we get \eqref{eq:tracecondition}.
By \Cref{lem:ball} and \eqref{eq:sandwich}, \Cref{q:smooth} has an
affirmative answer.
\end{proof}

\begin{proof}[Proof of the last assertion of \Cref{thm:polar}\textup{(i)}]
Let $u:=V_\theta$ and $E:=E_{\nK}(\alpha)$. We prove that $u$ is locally
bounded at any $x\in E$ such that $u|_C\not\equiv-\infty$ for every
irreducible curve $C\subset E$ passing through $x$.

In local coordinates $z$ centered at $x$, set $B_r:=\{|z|<r\}$ and
$S_r:=\partial B_r$. Let $\phi$ be a local potential of $\theta$.
It suffices to find a small $r>0$ such that $\inf_{S_r}u>-\infty$.
Indeed, for such an $r$, set $c:=\min\{\inf_{S_r}(u+\phi),\min_{\overline B_r}\phi\}$.
Since $c-\phi\le u$ on $S_r$, replacing $u$ by $\max(u,c-\phi)$ in $B_r$
gives a nonpositive $\theta$-psh function on $X$. Thus $u\ge c-\phi$
in $B_r$ by the definition of $V_\theta$.

If $x$ is isolated in $E$, $u$ is continuous on every small sphere $S_r$.
Otherwise, we claim that $\inf_{E\cap S_r}u>-\infty$ for almost every
sufficiently small $r>0$.

Let $\nu:\widetilde C\to C$ be the normalization of an irreducible curve
$C\subset E$ through $x$. Since $u\circ\nu\not\equiv-\infty$,
$(u+\phi)\circ\nu$ is subharmonic near each point of $\nu^{-1}(x)$.
Take a local coordinate $t$ centered at one of these points and put
$\sigma=z\circ\nu$. On a sufficiently small disc $D$ we have
\begin{equation}\label{eq:riesz}
 (u+\phi)\circ\nu(t)=H(t)+\int_D\log|t-\zeta|\,d\mu(\zeta)
\end{equation}
by the Riesz decomposition theorem, where $H$ is harmonic and $\mu$
is a finite positive measure. We may assume $|\sigma|<1$ and
$|\sigma'|\le L$ on $D$. Let $\lambda$ be the image of $\mu$ under
the map $\zeta\mapsto|\sigma(\zeta)|$. For any $s\in[0,1]$,
$\int_0^1\log(1/|r-s|)\,dr\le2\int_0^1\log(1/r)\,dr=2$.
Thus by Fubini's theorem
\begin{equation}\label{eq:radii}
 \int_0^1\left(\int_{[0,1]}\log\frac1{|r-s|}\,d\lambda(s)\right)dr
 \le 2\mu(D)<+\infty .
\end{equation}
If $|\sigma(t)|=r$, then $\big|r-|\sigma(\zeta)|\big|\le L|t-\zeta|$
and hence
\begin{equation}\label{eq:loglower}
 \int_D\log|t-\zeta|\,d\mu(\zeta)
 \ge -\mu(D)\log L-\int_{[0,1]}\log\frac1{|r-s|}\,d\lambda(s).
\end{equation}
By \eqref{eq:radii}, the lower bound in \eqref{eq:loglower} is finite
for almost all $r$ and is independent of $t$. Since $H-\phi\circ\nu$
is bounded on a smaller disc, applying \eqref{eq:riesz} to each of the
finitely many branches of $E$ at $x$, we get the claim.

Since $E$ has only finitely many singular points, by Sard's theorem
we can take such an $S_r$ disjoint from them and transversal to $E_{\rm reg}$.
We prove that $\inf_{S_r}u>-\infty$. Otherwise, by the claim and the
continuity of $u$ on $X\setminus E$, there exist $y\in E\cap S_r$ and
a sequence $\{z_j\}\subset S_r\setminus E$ such that $z_j\to y$
and $u(z_j)\to-\infty$. By transversality, we may
take real coordinates $(s_1,\ldots,s_{2n})$ at $y$ in which
\begin{equation}\label{eq:transverse}
      S_r=\{s_1=0\},\qquad E=\{s_3=\cdots=s_{2n}=0\}.
\end{equation}
For $z_j=(0,s_{2,j},\ldots,s_{2n,j})$, put $a_j=(0,s_{2,j},0,\ldots,0)$.
Then $a_j\in E\cap S_r$, $a_j\to y$ and $d(z_j,a_j)\le C d(z_j,E)$
for a constant $C$ independent of $j$. Since $\liminf_j u(a_j)>-\infty$,
by \Cref{lem:comparison} we get $\liminf_j u(z_j)>-\infty$, a contradiction.
Thus $u$ is locally bounded at $x$. In particular, this holds at any
$x\in E$ with $u(x)>-\infty$. Since $P(\alpha)\subseteq\NB(\alpha)
\subseteq E$, we get $P(\alpha)=\NB(\alpha)$.
\end{proof}

\section{Smooth approximation in dimension at least three}\label{sec:geom}

We first prove \Cref{thm:main}\textup{(ii)} for $n=3$. We shall find
two points $o,p\in X$ such that $v(p)=v(o)$ for any smooth $\omega$-psh
function $v$ on $X$, and construct a H\"older continuous function
$u\in\PSH(X,\omega)$ satisfying
\begin{equation}\label{eq:separate}
                     u(p)-u(o)=\log 2 .
\end{equation}

\subsection{The two points}\label{sec:twopoints}
Let $\Lambda:=\Z+i\Z$ and $B:=\C/\Lambda$. Denote by
$\chi\colon\Lambda\to S^1$ the character given by $\chi(1):=1$ and
$\chi(i):=e^{2\pi i\sqrt2}$, and by $F$ the unitary flat line bundle
defined by $(z,\xi)\sim(z+\lambda,\chi(\lambda)\xi)$ for $\lambda\in\Lambda$.
Set $Y:=\PP_B(F\oplus\OO_B)$. With respect to a flat unit frame of $F$,
let $[x:y]$ be the homogeneous fiber coordinates of $Y$. For $y\ne0$,
set $\xi:=x/y$. Note that $|\xi|$ is well defined.

Suppose that $Y$ and a smooth compact curve $\Gamma$ in a threefold
meet only at $p$. Let $(w,t,\xi)$
be local coordinates near $p$, where $w$ is a local coordinate on $B$.
For an integer $k\ge2$, assume that
\begin{equation}\label{eq:contact}
       Y=\{t=0\},\qquad \Gamma=\{t=w^k,\ \xi=1+w\},\qquad p=(0,0,1).
\end{equation}
Let $o$ be the point $\xi=0$ on the fiber through $p$.
Set $\rho_0(\xi):=\mathcal M_1(0,\log|\xi|^2-3)$.
Assume that $\omega$ is a smooth closed semipositive $(1,1)$-form on
the threefold satisfying
\begin{equation}\label{eq:rad}
          \omega|_\Gamma=0,\qquad \omega|_Y=\ddc\rho_0\quad(y\ne0).
\end{equation}
Note that $\rho_0=0$ near the closed unit disc and
$\rho_0=\log|\xi|^2-3$ near $\infty$.

Let $v$ be a bounded $\omega$-psh function near $Y\cup\Gamma$.
Assume that $v$ is H\"older continuous of exponent $\beta>1/k$ near $p$.
We claim that $v(o)=v(p)$. By \eqref{eq:rad}, $v|_\Gamma$ is constant.
Pulling back $v|_Y$ to $\C\times\PP^1$,
we get a bounded subharmonic function on each $\C\times\{\xi\}$.
By Liouville's theorem, the pullback is of the form $\rho(\xi)$.
Note that $\rho(\chi(\lambda)\xi)=\rho(\xi)$ for any $\lambda\in\Lambda$.
On each circle $|\xi|=r$, the set where $\rho$ attains its maximum
is closed and invariant under the dense subgroup $\chi(\Lambda)$ of $S^1$.
Hence $\rho$ is radial.

Since $\rho_0$ vanishes near the closed unit disc, $\rho$ is subharmonic
there. As $\rho$ is radial, $f(r):=\rho(e^r)$ is convex on $(-\infty,0]$.
Moreover, $f$ is nondecreasing since it is bounded.
For $w<0$ sufficiently close to $0$, by \eqref{eq:contact} and
$v|_\Gamma=v(p)$, we have
\begin{equation}\label{eq:tangent}
 |f(\log(1+w))-f(0)|=|v(w,0,1+w)-v(w,w^k,1+w)|\le C|w|^{k\beta}
\end{equation}
for some $C>0$. As $k\beta>1$, we get $f'_-(0)=0$. For $r<0$,
$0\le(f(0)-f(r))/(-r)\le f'_-(0)$ by monotonicity and convexity.
Thus $f$ is constant on $(-\infty,0]$. By the submean value inequality
and upper semicontinuity at $0$, we get
\begin{equation}\label{eq:equalvalues}
     v(o)=\rho(0)=\lim_{r\to-\infty}f(r)=f(0)=v(p).
\end{equation}
In particular, this holds for any smooth $\omega$-psh function $v$.

\subsection{Construction of the threefold}
Let $k=2d$, where $d\ge4$ is an integer. To get \eqref{eq:contact},
we first construct a ruled surface over $B$ with two sections having
contact of order $k$ at one point. In what follows we use the additive
notation for line bundles and omit the pullbacks.

By Riemann--Roch, $h^0(B,F\otimes\OO_B([0]))=1$. Denote by $c$ the
zero of a nonzero section. Then $c\ne0$ as $F$ is nontrivial. Thus
$F\simeq\OO_B([c]-[0])$. Take a meromorphic section $\eta$ of $F$ with
divisor $[c]-[0]$. In a flat unit frame near its simple pole we may
choose $b_0\in B\setminus\{0,c\}$ with $\eta'(b_0)\ne0$. Multiplying
$\eta$ by a constant, we may assume $\eta(b_0)=1$.

Let $s_0$ be the canonical section of $L:=\OO_B(d[b_0])$. As
$\deg L(-[0]-[c]-[b_0])=d-3>0$, by Riemann--Roch the evaluation map
at $0,c,b_0$ is surjective. We can thus take $m\in H^0(B,L)$ with
\begin{equation}\label{eq:valuesm}
        m(0)=-s_0(0),\qquad m(c)=s_0(c),\qquad m(b_0)\ne0 .
\end{equation}
Set
\[
       a_+:=(m+s_0)\eta,\qquad a_-:=(m-s_0)/\eta,\qquad s:=s_0^2.
\]
By the choice of $m(0)$ and $m(c)$, $a_\pm\in H^0(B,L\pm F)$.
Note that $m^2-a_+a_-=s$. In particular, $m$ and $a_-$ have no common
zero as $s$ vanishes only at $b_0$. In the above frame we take
$w:=a_+/m-1$ as a local coordinate near $b_0$. In fact, as $s_0$
vanishes to order $d$, $w(b_0)=0$ and $w'(b_0)=\eta'(b_0)\ne0$.

Let $S:=\PP_B(\OO_B\oplus L^{-2})$, $J:=\OO_S(1)$ and let $z_0,z_1$
be the homogeneous fiber coordinates, which are sections of $J,J-2L$,
respectively. The two sections $[1:0]$ and $[m^4:s]$ of $S$ meet only
over $b_0$ with multiplicity $\operatorname{ord}_{b_0}(s/m^4)=2d=k$.

We now construct a $\PP^1$-bundle over $S$ so that the inverse image
of $[1:0]$ is $Y$ and $[m^4:s]$ lifts to $\Gamma$.
For $(r_1,r_2,y)\in(L-2J)\oplus(L+F-2J)\oplus\OO_S$, consider the equation
\begin{equation}\label{eq:kernel}
 m z_0^3 r_1+a_-(z_0+s z_1)^3r_2=(s z_0-m^4z_1)y .
\end{equation}
Both sides take values in $2L+J$. If the coefficients of $r_1$ and $y$
vanish, then $m=z_0=0$, so $a_-(sz_1)^3\ne0$. Thus \eqref{eq:kernel}
defines a subbundle $V$ of rank two. Set:
\[
 q\colon X:=\PP_S(V)\to S,\qquad H:=\OO_X(1),\qquad
 Y:=\{z_1=0\},\qquad \Gamma:=\{r_1=r_2=0\}.
\]
Here $r_1,r_2,y$ denote the corresponding sections of $H+L-2J,H+L+F-2J,H$
on $X$, respectively. By \eqref{eq:kernel}, $q$ maps $\Gamma$
isomorphically onto $[m^4:s]$.

Near $[1:0]$, take $z_0$ as a frame of $J$ and let $T:=z_1/z_0$.
For $1+sT\ne0$ and $(x,y)\in F\oplus\OO_B$, the pair $(r_1,r_2)$ given by
\begin{equation}\label{eq:solution}
       r_1=m(1-m^2T)y-a_-x,\qquad (1+sT)^3r_2=mx-a_+y
\end{equation}
satisfies \eqref{eq:kernel} since $m^2-a_+a_-=s$.
Since $m$ and $a_-$ have no common zero, the map $(x,y)\mapsto(r_1,r_2,y)$
given by \eqref{eq:solution} is injective on each fiber. As both bundles
have rank two, it gives an isomorphism from the pullback of $F\oplus\OO_B$
onto $V$ near $[1:0]$.
In particular, $Y=\PP_B(F\oplus\OO_B)$.

It remains to verify \eqref{eq:contact} at the unique point $p$ of
$Y\cap\Gamma$ over $b_0$. Near $b_0$, $e:=s/(m^4w^k)$ is a frame
of $L^{-2}$. Write $T=te$. Then $Y=\{t=0\}$. On $\Gamma$, we have
$T=s/m^4=w^ke$ and $r_2=0$, so $t=w^k$ and $\xi=x/y=a_+/m=1+w$
by \eqref{eq:solution}.

\subsection{A smooth semipositive metric}
We first construct a psh weight $\Psi$ of $H$ with poles along $Y\cup\Gamma$.
We shall use $\Psi$ twice to extend weights of $H$ to $X$.

Take a positive metric on $L$ and the induced metric on $J$. Let
$\phi_L,\phi_J$ be their weights and $\lambda,\sigma$ their curvatures,
respectively. By the proof of \Cref{lem:bundle}, $\sigma\ge0$ and
$\sigma+\lambda>0$ on $S$.

Note that $z_1r_1$ and $z_1r_2$ are sections of $H-J-L$ and $H-J-L+F$,
respectively. Using flat unit frames of $F$, set:
\[
 \Psi:=\phi_J+\phi_L+\log\big(|z_1r_1|^2+|z_1r_2|^2\big).
\]
Then $\{\Psi=-\infty\}=Y\cup\Gamma$ and $\ddc\Psi\ge q^*(\sigma+\lambda)$.
Let $\Phi_H$ be the weight of $H$ induced by the direct sum metric
restricted to $V$. By definition,
\begin{equation}\label{eq:metric}
 \Phi_H+\phi_L=\log\big(e^{2\phi_J}(|r_1|^2+|r_2|^2)+e^{\phi_L}|y|^2\big).
\end{equation}
Since $\phi_J$ and $\phi_L$ are psh, so is the right-hand side of
\eqref{eq:metric}. On each fiber of $q$ its curvature is the
Fubini--Study form induced by the metric on $V$. As $2\sigma+\lambda>0$
on $S$, we get
\begin{equation}\label{eq:strict}
 \ddc(\Phi_H+2\Psi)\ge\ddc(\Phi_H+\phi_L)+q^*(2\sigma+\lambda)>0 .
\end{equation}
The right-hand side of \eqref{eq:strict} is an integral K\"ahler form,
so $X$ is projective. Moreover, $\frac13\ddc(\Phi_H+2\Psi)$ is a K\"ahler
current in $c_1(H)$ smooth off $Y\cup\Gamma$. In particular, $H$ is big.

Recall that near $Y$, $x$ and $y$ in \eqref{eq:solution} are sections
of $H+F$ and $H$, respectively, without common zeros. Since $y$ does
not vanish on $\Gamma$, we can define a smooth psh weight $W$ of $H$
near $Y\cup\Gamma$ as follows.
\[
 W=\begin{cases}
   \mathcal M_1(\log|y|^2,\log|x|^2-3)&\text{in a neighborhood of }Y,\\
   \log|y|^2&\text{in a neighborhood of }\Gamma.
 \end{cases}
\]
Indeed, the first weight coincides with $\log|x|^2-3$ near $\{y=0\}$
and with $\log|y|^2+\rho_0(x/y)$ where $y\ne0$. As $x(p)/y(p)=1$
and $\rho_0=0$ near $1$, both weights coincide with $\log|y|^2$
near $p$. Since $Y\cap\Gamma=\{p\}$, we may shrink the neighborhoods
so that the two definitions agree on their intersection.

For later use, we give the extension of an arbitrary continuous psh
weight $W$ of $H$ defined on an open set $U\supset Y\cup\Gamma$.
Take an open set $\Omega\ne X$ with $Y\cup\Gamma\subset\Omega\Subset U$
and put $C:=3+\max_{\partial\Omega}(W-\Psi)$. Then $\Psi+C>W+2$ near
$\partial\Omega$ and $\Psi+C<W-2$ near $Y\cup\Gamma$ since $\Psi=-\infty$
there. It follows from the definition of $\mathcal M_1$ that
\[
 \widetilde W=\begin{cases}
        \mathcal M_1(W,\Psi+C)&\text{on }\Omega,\\
        \Psi+C&\text{on }X\setminus\Omega
 \end{cases}
\]
is a psh weight of $H$ on $X$ agreeing with $W$ near $Y\cup\Gamma$.
Moreover, if $W$ is smooth (resp.\ H\"older continuous), so is $\widetilde W$.

For the smooth weight $W$ given above, set $\Phi:=\widetilde W$ and
$\omega:=\ddc\Phi$. By the definition of $W$, we have \eqref{eq:rad}.
By \eqref{eq:rad}, $\int_Y\omega^2=\int_\Gamma\omega=0$, so that
$Y\cup\Gamma\subseteq E_{\nK}([\omega])$ by \eqref{eq:null}.
The converse inclusion follows from \eqref{eq:strict} since
$\Phi_H+2\Psi$ is smooth off $Y\cup\Gamma$.

\subsection{A H\"older continuous function separating the two points}\label{sec:separation}
We use the metrics given by $\Phi,\phi_J,\phi_L$ and the flat metric
on $F$. Note that $\|x(o)\|=0$ and $\|x(p)\|=1$. To get
\eqref{eq:separate}, we shall extend $\log(1+\|x\|^2)$ on $Y$ and the
constant $\log 2$ on $\Gamma$ to an $\omega$-psh function on $X$. Set:
\[
 a:=\|z_1\|^{1/(4k)},\qquad b:=(\|r_1\|^2+\|r_2\|^2)^{1/(8k)}.
\]
Then $Y=\{a=0\}$ and $\Gamma=\{b=0\}$. Define $U_Y$ near $Y$ and
$U_\Gamma$ on $X$ as follows:
\[
 U_Y:=1+\|x\|^2+ab^2,\qquad U_\Gamma:=2+a^2b .
\]
By the choice of the metrics, $8k\ddc\log a\ge2\lambda-\sigma$ and
$8k\ddc\log b\ge2\sigma-\lambda-\omega$. It follows that
\begin{equation}\label{eq:cubic}
 8k\ddc\log(ab^2)\ge3\sigma-2\omega,\qquad
 8k\ddc\log(a^2b)\ge3\lambda-\omega .
\end{equation}
Since $\log\|x\|^2$ is $\omega$-psh, by \eqref{eq:cubic} both
$\log U_Y$ and $\log U_\Gamma$ are $\omega$-psh.

We claim that near $p$, $U_Y>U_\Gamma$ on $b=2a>0$ and
$U_Y<U_\Gamma$ on $a=2b>0$. In fact, take $z_0=y=1$. Then
$\|x\|=|\xi|$ since $\Phi=\log|y|^2$ near $p$. By \eqref{eq:solution},
$r_1=m^3e(w^k-t)-a_-(\xi-1-w)$ and $(1+sT)^3r_2=m(\xi-1-w)$.
Set $\delta:=\max\{a,b\}$. Since $z_1=te$, by the definitions of $a,b$
we have $|t|+|r_1|+|r_2|\le C\delta^{4k}$. As $me\ne0$ near $p$,
the above expressions for $r_1,r_2$ give, for some $C>0$,
\begin{equation}\label{eq:contactestimate}
 |w|^k+|\xi-1-w|\le C\delta^{4k},\qquad
 \big||\xi|^2-1\big|\le C\delta^4 .
\end{equation}
On $b=2a$ or $a=2b$, we have
\begin{equation}\label{eq:edge}
 U_Y-U_\Gamma=|\xi|^2-1+ab(b-a),\qquad ab|b-a|=\delta^3/4 .
\end{equation}
Since $C\delta^4<\delta^3/4$ for $0<\delta<1/(4C)$, the claim follows
from \eqref{eq:contactestimate} and \eqref{eq:edge}.

Since $\Gamma\cap\{a\le2b\}=Y\cap\{b\le2a\}=\{p\}$, we can take
a neighborhood $N$ of $Y\cup\Gamma$ such that the claim holds in $N$
and $U_Y$ is defined on $N\cap\{a\le2b\}$. On $N$, set:
\[
 U:=\begin{cases}
 U_Y & \text{if } b>2a,\\
 \max\{U_Y,U_\Gamma\} & \text{if } a\le2b\ \text{and }b\le2a,\\
 U_\Gamma & \text{if } a>2b .
 \end{cases}
\]

By the claim, $U=U_Y$ near $\{b=2a>0\}$ and $U=U_\Gamma$ near
$\{a=2b>0\}$ in $N$. Hence $\log U$ is $\omega$-psh on $N\setminus\{p\}$.
As $U_Y(p)=U_\Gamma(p)$, $U$ is continuous at $p$. Thus $\log U$
is $\omega$-psh on $N$.

We only need to check the H\"older continuity of $U$ near $p$.
For any line segment $I$ near $p$, we have
$\osc_I U\le\osc_I U_Y+\osc_I U_\Gamma$, since $U(I)$ is an interval
contained in $U_Y(I)\cup U_\Gamma(I)$. As $a^{4k},b^{4k}$ are locally
Lipschitz continuous, this gives the H\"older continuity of $U$ with
exponent $1/(4k)$. Take $W:=\Phi+\log U$. Since $\widetilde W=W$ near
$Y\cup\Gamma$, the H\"older continuous $\omega$-psh function
$u:=\widetilde W-\Phi$ satisfies $u(o)=0$ and $u(p)=\log 2$, as
required in \eqref{eq:separate}.

\begin{proof}[Conclusion of the proof of \Cref{thm:main}\textup{(ii)}]
Let $v_j$ be smooth $\omega$-psh functions on $X$. If $v_j\to u$
pointwise on $X$, then by \eqref{eq:equalvalues} we have
\begin{equation}\label{eq:pointwise}
       u(p)=\lim_{j\to\infty}v_j(p)=\lim_{j\to\infty}v_j(o)=u(o),
\end{equation}
which contradicts \eqref{eq:separate}.

For $n>3$, let $\pi:\widehat X\to X$ and $\theta:=\pi^*\omega+2\tau$
be as in \Cref{lem:bundle} with $r=n-3$. Then $\theta$ is smooth,
semipositive and big, and $u\circ\pi$ is a H\"older continuous
$\theta$-psh function on $\widehat X$. If a sequence of smooth $\theta$-psh
functions $v_j$ converges pointwise to $u\circ\pi$, then $v_j\circ\iota$
are smooth $\omega$-psh functions since $\iota^*\theta=\omega$. Moreover,
$v_j\circ\iota\to u$ pointwise on $X$ since $\pi\circ\iota=\mathrm{id}_X$.
This contradicts the case $n=3$.
\end{proof}

\subsection{A uniform H\"older exponent}\label{sec:holder}
Varying $k$ in \eqref{eq:contact}, we obtain the following corollary
(cf.\ \cite[p.~621]{DDGHKZ}). We use a smooth Riemannian metric on $X$
to define $C^{0,\beta}(X)$.

\begin{corollary}\label[corollary]{cor:holder}
For any $n\ge3$ and $0<\beta\le1$, there exist a projective $n$-fold
$X$, a smooth closed semipositive $(1,1)$-form $\theta$ and a smooth
function $0<f<2$ with $\int_X\theta^n=\int_X f\theta^n=1$ such that the
solution of
\begin{equation}\label{eq:ma}
 (\theta+\ddc\varphi)^n=f\theta^n,\qquad
 \varphi\in\PSH(X,\theta)\cap L^\infty(X),\qquad \sup_X\varphi=0
\end{equation}
does not belong to $C^{0,\beta}(X)$.
\end{corollary}
\begin{proof}
Choose an integer $d\ge4$ such that $k:=2d>1/\beta$. For $n>3$,
we still denote by $X,\omega,u$ the manifold $\widehat X$, the form
$\pi^*\omega+2\tau$ and the function $u\circ\pi$, respectively. We
identify the threefold with its image under $\iota$. In either case
$E:=E_{\nK}([\omega])=Y\cup\Gamma$.

We first find $h\in C^\infty_c(X\setminus E)$ such that
$(P_\omega h)(o)<(P_\omega h)(p)$. We may assume $\sup_X u=0$.
By \eqref{eq:separate}, we can take $c$ such that $u(o)<c<u(p)$.
Note that on the threefold $\Phi=\log|y|^2$ in a neighborhood of $o$.
Taking a small closed holomorphic disc $\Delta$ in the threefold transversal
to $Y$ at $o$ and using $\iota^*\tau=0$ if $n>3$, we have
\begin{equation}\label{eq:disc}
        \Delta\subset\{u<c\},\qquad \Delta\cap E=\{o\},\qquad
        \omega|_\Delta=0.
\end{equation}
Let $\chi\in C_c^\infty(\{u<c\}\setminus E)$ be a cut-off function
such that $0\le\chi\le1$ and $\chi=1$ in a neighborhood of $\partial\Delta$.
For any $0<\eps<1$, put $h:=\eps c\chi$ and $v:=P_\omega h$.
Since $u<c\le c\chi$ on $\operatorname{supp}\chi$ and $u\le0$ elsewhere,
$\eps u\le h$. As $\eps u$ is $\omega$-psh, we get $\eps u\le v\le h$.
Applying the maximum principle to the subharmonic function $v|_\Delta$, we get
\begin{equation}\label{eq:envelopeseparation}
              v(o)\le\max_{\partial\Delta}h=\eps c<\eps u(p)\le v(p).
\end{equation}

Take $\psi$ as in \eqref{eq:barrier} for $\omega$.
Set $a:=\min_{\operatorname{supp}\chi}\psi-3$ and
$b:=\frac1{4n}\mathcal M_1(\psi,a)$. Then $4nb$ is smooth and $\omega$-psh,
and $4nb=\psi$ near $\operatorname{supp}\chi$. Thus
$\theta:=\omega+\ddc b\ge(1-\frac1{4n})\omega$, with strict inequality
on $\operatorname{supp}\chi$. For small $\eps$, we get
$(1-\frac1{4n})(\omega+\ddc h)\le\theta$. On $\{v=h\}$,
$\omega+\ddc h\ge0$ by the submean value inequality on complex lines.
Thus by \cite[Corollary~3.4\textup{(i)}]{DNT}, we have
\begin{equation}\label{eq:contactmass}
 (\theta+\ddc(v-b))^n=\mathbf1_{\{v=h\}}(\omega+\ddc h)^n=g\theta^n,
 \qquad 0\le g\le(1-\tfrac1{4n})^{-n}\le\tfrac43 .
\end{equation}
Here we set $g=0$ on $\{\theta^n=0\}$. Since $v-b$ is bounded, by
\eqref{eq:contactmass} we have $\int_X g\theta^n=\int_X\theta^n=:V$.

Fix a K\"ahler form $\kappa$ and write $\theta^n=\rho\kappa^n$.
Take $g_j\in C^\infty(X)$ such that $0<g_j<4/3$ and $g_j\to g$
in $L^1(\kappa^n)$. Set $f_j:=Vg_j/\int_X g_j\theta^n$.
Since $\int_X g_j\theta^n\to V$, we have $0<f_j<2$ for large $j$.

Let $\varphi:=v-b-\sup_X(v-b)$. By \eqref{eq:contactmass},
$(\theta+\ddc\varphi)^n=\rho g\kappa^n$. Denote by $\varphi_j$ the unique
bounded solution of \eqref{eq:ma} with $f=f_j$
(see \cite[Theorems~A and~B]{BEGZ}). As $\rho f_j\to\rho g$ in
$L^1(\kappa^n)$, by \cite[Proposition~A$'$]{GZ} we get
$\varphi_j\to\varphi$ in $L^1(\kappa^n)$. Moreover, $\kappa^n$ satisfies
$H(\infty)$ (see \cite[Definition~2.6]{GZ}) and $\rho f_j,\rho g$ are
uniformly bounded in $L^2(\kappa^n)$. Applying \cite[Proposition~5.2]{GZ}
first to $(\varphi_j,\varphi)$ and then to $(\varphi,\varphi_j)$, we
get $\varphi_j\to\varphi$ uniformly on $X$.
In particular, by \eqref{eq:envelopeseparation} we have
$(\varphi_j+b)(p)-(\varphi_j+b)(o)\to v(p)-v(o)>0$.

Recall that $\beta>1/k$. By \eqref{eq:equalvalues}, the $\omega$-psh
function $\varphi_j+b$ cannot be H\"older continuous of exponent $\beta$
for large $j$ (restrict to the section for $n>3$). As $b$ is smooth,
$\varphi_j\notin C^{0,\beta}(X)$. Multiplying $\theta$ and $\varphi_j$
by $V^{-1/n}$, we get the corollary.
\end{proof}

\section{A nef and big class with nonclosed polar locus}\label{sec:nef}

By \Cref{lem:bundle}, to prove \Cref{thm:polar}\textup{(ii)}, we only
need to find a projective surface $S$ and a nef $(1,1)$-class $[\gamma]$ on $S$
such that $S_\gamma=\{V_\gamma=-\infty\}$ is dense in $S$. We first
consider the case where $S_\gamma$ is a nodal curve. We shall vary
$S$ and $[\gamma]$ so that this curve meets a given open set.

\subsection{Two points on a surface}\label{sec:twopts}
Let $Q:=\PP^1\times\PP^1$, and let $D$ be the closure in $Q$ of the curve
$x^2-y^2=1$. Then $D$ is a rational curve of bidegree $(2,2)$ with
a node at $(\infty,\infty)$. Take a general pencil in $|\OO_Q(2,2)|$
containing $D$. It has eight simple base points and each member is
irreducible and reduced. In fact, the sums of two nonzero effective
divisors form a closed subset of dimension at most six in
$|\OO_Q(2,2)|=\PP^8$, and $[D]$ does not belong to this subset.

Blow up $Q$ at seven of the eight points. Denote by $B$ the resulting
surface, by $o$ the remaining point and still by $D$ the strict transform
of $D$. Then $D\sim-K_B$, $D^2=1$ and $\OO_D(D)\simeq\OO_D(o)$.
For any irreducible curve $R$ on $B$, take a member $D'$ of the pencil
through a point of $R$. If $R=D'$, $D\cdot R=1$. Otherwise,
$D\cdot R=D'\cdot R>0$.

Take a coordinate $z$ on the normalization $\PP^1$ of $D$ such that
$0,\infty$ lie over the node and $o$ corresponds to $1$. For any
$p\in D_{\rm reg}=\C^*$, the function $(z-1)/(z-p)$ has divisor $o-p$
on $\PP^1$ and takes the values $1/p$ and $1$ at $0$ and $\infty$,
respectively. Hence $\OO_D(o-p)$ is obtained from the trivial line bundle
on $\PP^1$ by identifying $(0,v)$ with $(\infty,pv)$
(see \cite[\S7.2]{QG}).

For distinct $u,v\in B$, denote by $B_{u,v}$ the blowup of $B$ at $u,v$.
Fix $p\in D_{\rm reg}$ with $|p|\ne1$ and $q\in B\setminus D$.
For the strict transform $\widetilde D$ of $D$ on $B_{p,q}$, we have
\begin{equation}\label{eq:normal}
 \widetilde D^2=0,\qquad N_{\widetilde D/B_{p,q}}\simeq\OO_D(o-p).
\end{equation}
Thus $[\widetilde D]$ is nef. Since $\deg N_{\widetilde D/B_{p,q}}=0$
and $|p|\ne1$, the normal bundle is topologically trivial but not unitary
flat. Let $\phi_{\widetilde D}$ be the divisorial weight of
$\OO_{B_{p,q}}(\widetilde D)$. By \cite[Theorem~1.1\textup{(ii)}]{Koi},
$\phi_{\widetilde D}$ has minimal singularities. Hence for any psh weight
$\phi$ of the same line bundle, $\phi-\phi_{\widetilde D}$ is psh on
$B_{p,q}\setminus\widetilde D$ and locally bounded above near $\widetilde D$.
It extends to a psh function on $B_{p,q}$ and is therefore constant.
Thus the current of integration over $\widetilde D$ is the only closed
positive current in its class. For any $c>0$ and
any smooth representative $\gamma$ of $c[\widetilde D]$, we have
$S_\gamma=\widetilde D$.

\subsection{Inverse images of the nodal curve}
We shall take $p'$ arbitrarily close to $p$ so that the blowup of $B$
at $p'$ admits an elliptic pencil with no reducible fibers. Given a
neighborhood of $p$, take a smooth member $C$ of the pencil meeting
it. By adjunction, $C$ has genus one.

Take $o$ as the origin of $C$. Since $B$ is rational,
$G:=\operatorname{Im}(\Pic(B)\to\Pic(C))$ is finitely generated.
For any sufficiently large prime $m$, we can choose $p'$ of order $m$
in the given neighborhood by writing $C$ as the real torus $\R^2/\Z^2$.
Taking $m$ larger than the order of the torsion subgroup of $G$, we see
that $\xi:=\OO_C(o-p')$ has order $m$ and
\begin{equation}\label{eq:torsion}
             \xi^a\notin G\qquad(1\le a<m).
\end{equation}
Since $C\cap D=\{o\}$, we have $p'\notin D$.

Let $Y:=\operatorname{Bl}_{p'}B$. We still denote by $C,D$ their strict
transforms on $Y$. Set $F:=[C]=-K_Y$. Since $\OO_C(C)\simeq\OO_C(o)$
before the blowup, we have $F|_C\simeq\xi$. Consider the exact sequences
\begin{equation}\label{eq:restrictC}
 0\longrightarrow\OO_Y((\ell-1)F)\longrightarrow\OO_Y(\ell F)
 \longrightarrow \xi^\ell\longrightarrow0,\qquad 1\le\ell\le m .
\end{equation}
For $1\le\ell<m$, $\xi^\ell$ is a nontrivial line bundle of degree
zero on $C$. Hence $H^i(C,\xi^\ell)=0$ for $i=0,1$. Since
$H^1(Y,\OO_Y)=0$, by \eqref{eq:restrictC} and induction we have
$h^0(Y,\ell F)=1$ and $H^1(Y,\ell F)=0$ for $0\le\ell<m$.
Taking $\ell=m$ in \eqref{eq:restrictC} and identifying $\xi^m$ with
$\OO_C$, we can lift $1\in H^0(C,\OO_C)$ to a section of $\OO_Y(mF)$.
Its divisor is disjoint from $mC$ and these two divisors generate
the pencil $|mF|$. In particular, $|mF|$ is base point free.

Let $\sum_{i=1}^l n_iR_i\ne mC$ be a fiber, where the $R_i$ are
distinct irreducible curves and $n_i\ge1$. As $\Pic(Y)=\Pic(B)\oplus\Z F$,
write $R_i\sim L_i+a_iF$ with $L_i\in\Pic(B)$ and $a_i\in\Z$, omitting
pullbacks. We have $L_i\cdot D=L_i\cdot F=0$ since $R_i\cap C=\varnothing$
and $F^2=0$. Each $R_i$ maps onto a curve on $B$ as the exceptional curve
meets $C$. Since $p'\notin D$ and $D\cdot F=1$, by \Cref{sec:twopts}
we get
\begin{equation}\label{eq:multiplicities}
     a_i=D\cdot R_i>0,\qquad \sum_{i=1}^l n_i a_i=mF\cdot D=m .
\end{equation}
Restricting $\OO_Y(R_i)$ to $C$, we get $\xi^{a_i}\simeq L_i^{-1}|_C\in G$.
By \eqref{eq:torsion}, $a_i\ge m$ for each $i$. Thus \eqref{eq:multiplicities}
gives $l=n_1=1$. Hence each fiber other than $mC$ is reduced and
irreducible. By Bertini's theorem and adjunction, a general member
of $|mF|$ is a smooth curve of genus one.

Thus $Y$ is an unnodal Halphen surface of index $m$. Denote by $A$
the pullback of $\OO_Q(1,-1)$ to $Y$. Note that
$A\cdot F=A\cdot D=0$ and $A^2=-2$. In particular, the image of $A$
in $K_Y^\perp/\Z K_Y$ is nonzero. Let $g=f_A$ be the parabolic
automorphism associated to $A$ in \cite[\S3.3.3, (3.7)]{Gri}. On each
smooth fiber, $g$ is a translation. Set $D_k:=g^{-k}(D)$.
We claim that $D_k$ meets any given nonempty open set in $Y$ for all
sufficiently large $k$.

Since $D\cdot mF=m$, $D$ is a multisection. Take a small disc $\Delta$
of regular values avoiding the image of the node and the branch values
of the map from the normalization of $D$ to the base. Taking one branch
of $D$ over $\Delta$ as the zero section, we can write
$g(z,t)=(z,t+\beta(z))$ in real period coordinates, where
$\beta\colon\Delta\to\R^2/\Z^2$. We may choose $\Delta$ so that the
given open set contains $\Delta\times\Omega$ for some open ball $\Omega$
in the torus. By \cite[Lemma~3.9]{CDu}, $\beta(\Delta)$ has nonempty
interior. Thus $-k\beta(\Delta)=\R^2/\Z^2$ for all large $k$, and
the graph of $-k\beta$ in $D_k$ meets $\Delta\times\Omega$.

\subsection{The next pair of points}\label{sec:next}
Let $W\Subset B\setminus\{p,q\}$ be a ball. Fix $p'$ sufficiently close
to $p$ as above, so that we can regard $W$ and a neighborhood of $q$
as open sets in $Y$. For all large $k$, $D_k$ meets $W$. Since the same
holds for every neighborhood of $q$, we may choose $q_k\in D_k$
outside $\overline W$ with $q_k\to q$. Since $g^k$ maps $D_k$ isomorphically
onto $D$ and $\{x\in D_{\rm reg}:|x|\ne1\}$ is dense in $D$, we may
further require that $p_k:=g^k(q_k)$ belong to this set.

Now $g^k$ lifts to an isomorphism
\begin{equation}\label{eq:move}
 \rho_k\colon B_{p',q_k}=\operatorname{Bl}_{q_k}Y
 \longrightarrow\operatorname{Bl}_{p_k}Y=B_{p_k,p'}
\end{equation}
sending the strict transform $\widetilde D_k$ of $D_k$ to that of $D$.
Since $p'\notin D$, applying \Cref{sec:twopts} to $(p_k,p')$, we see
that $[\widetilde D_k]$ is nef and $V_\gamma=-\infty$ on $\widetilde D_k$
for any smooth representative $\gamma$ of $c[\widetilde D_k]$, $c>0$.

For $u\ne v$ in $B$, we identify $H^2(B_{u,v},\R)$ with
$H^2(B,\R)\oplus\R^2$ by taking the exceptional classes in the order
$u,v$. We identify line bundles with their first Chern classes and
omit pullbacks. Let $R_k$ denote the exceptional class over $q_k$.
As $D_k$ is smooth at $q_k$, by \cite[(3.7)]{Gri} applied to $kA$,
\begin{equation}\label{eq:stricttransform}
  [\widetilde D_k]=(g^k)^*[D]-R_k=[D]+kmA+k^2m^2F-R_k .
\end{equation}
Here we used $K_Y=-F$, $D\cdot F=1$, $D\cdot A=0$ and $A^2=-2$.
Since $R_k$ corresponds to $(0,0,1)$, dividing \eqref{eq:stricttransform}
by $k^2m^2$, we get
\begin{equation}\label{eq:newray}
 \frac{[\widetilde D_k]}{k^2m^2}
 = F+\frac{A}{km}+\frac{[D]-R_k}{k^2m^2}\longrightarrow F .
\end{equation}
Since $C\sim D$ on $B$, the coordinates of $F$ on $B_{p',q_k}$ and
those of $[\widetilde D]$ on $B_{p,q}$ are both $([D],-1,0)$.

\subsection{Choice of the surface and the class}\label{sec:baire}

Take $p_0,q_0$ as in \Cref{sec:twopts} off the exceptional curves of $B$,
so that $B_{p_0,q_0}$ is the blowup of $Q$ at nine distinct points.
Varying the ordered nine points in a small polydisc $T\subset Q^9$,
we obtain a family $S_t$, $t\in T$.

Note that the trivial deformation of $Q$ over a point is complete
as $H^1(Q,T_Q)=0$. Since the nine centers are distinct and vary
independently, applying \cite[Proposition~5.3]{DeG} successively to
the nine blowups, we get that the family $\{S_t\}_{t\in T}$ is complete
at any $t\in T$.

We identify all the $S_t$ with a fixed manifold $M$ by a smooth
trivialization. The classes of the two rulings and of the nine
exceptional divisors form a basis of $H^2(M,\R)$. Fix smooth metrics
on the corresponding line bundles on the family and denote by
$\gamma_{t,1},\ldots,\gamma_{t,11}$ their curvatures on $S_t$. Put
\[
 \mathcal Z:=\overline{\{(t,cf^*[\widetilde D]):\ t\in T,\ c>0,\
              f\colon S_t\xrightarrow{\sim}B_{p,q}\}},
\]
where $p,q$ vary as in \Cref{sec:twopts} and we take the closure in
$T\times H^2(M,\R)$. For $z=(t,\eta)\in\mathcal Z$ with
$\eta=\sum_{\ell=1}^{11}\eta_\ell[\gamma_{t,\ell}]$, put
\[
 \gamma_z:=\sum_{\ell=1}^{11}\eta_\ell\gamma_{t,\ell},\qquad
 V(z,x):=V_{\gamma_z}(x),\quad x\in M.
\]
We put $V_{\gamma_z}\equiv-\infty$ if $\PSH(S_t,\gamma_z)=\varnothing$.

\begin{proof}[Proof of \Cref{thm:polar}\textup{(ii)}]
Fix a smooth family of K\"ahler forms $\kappa_t$ on $S_t$ and let
$\mathcal U$ be a countable basis of nonempty open sets of $M$.
To get a nef class with a dense set of poles, we shall impose the
following two conditions on $z=(t,\eta)$ for each integer $j\ge1$
and each $U\in\mathcal U$.
\begin{equation}\label{eq:step}
 \eta+j^{-1}[\kappa_t]\ \text{is K\"ahler},\qquad
 \inf_U V(z,\cdot)<-j .
\end{equation}

Let $\mathcal Z_{j,U}$ consist of the pairs in $\mathcal Z$ satisfying
\eqref{eq:step}. We show that $\mathcal Z_{j,U}$ is open and dense in
$\mathcal Z$. The first condition in \eqref{eq:step} is open. Indeed,
by compactness, if $\gamma_z+j^{-1}\kappa_t+\ddc h>0$ on $S_t$ for
some $h\in C^\infty(M,\R)$, the same $h$ works for all nearby pairs.

For the second condition, let $V^*$ be the upper semicontinuous
regularization of $V$ on $\mathcal Z\times M$. We show that $V^*=V$.
In a local holomorphic coordinate chart of the family, denote by $\phi_z$
the linear combination of the weights of the above metrics with coefficients
$\eta_\ell$. Then $\ddc\phi_z=\gamma_z$ on $S_t$. Fix $(z,x)$ with
$V^*(z,x)>-\infty$ and choose $(z_i,x_i)\to(z,x)$ with
$V(z_i,x_i)\to V^*(z,x)$. For $a\in\C^2$ small and $|\zeta|\le1$, put
$v_i(\zeta)=(V(z_i,\cdot)+\phi_{z_i})(x_i+\zeta a)$ and
$v(\zeta)=(V^*(z,\cdot)+\phi_z)(x+\zeta a)$. As $\phi_{z_i}\to\phi_z$
locally uniformly and $V\le0$, we have $\limsup_i v_i\le v$ and
$v_i\le C$ for some $C$ independent of $i$. By subharmonicity of
$v_i$ and Fatou's lemma applied to $C-v_i$, we get
\begin{equation}\label{eq:submean}
 v(0)=\lim_i v_i(0)\le\limsup_i\frac1{2\pi}\int_0^{2\pi}
 v_i(e^{\sqrt{-1}\theta})\,d\theta\le\frac1{2\pi}
 \int_0^{2\pi} v(e^{\sqrt{-1}\theta})\,d\theta .
\end{equation}
By \eqref{eq:submean}, $V^*(z,\cdot)$ is $\gamma_z$-psh or identically
$-\infty$. Since $V^*\le0$, we have $V^*(z,\cdot)\le V_{\gamma_z}$,
hence $V^*=V$. This proves the openness of $\mathcal Z_{j,U}$.

For the density, we only need to prove that
$(t,cf^*[\widetilde D])\in\overline{\mathcal Z_{j,U}}$ for any
$f\colon S_t\xrightarrow{\sim}B_{p,q}$ as above and any $c>0$.
By \Cref{sec:twopts}, $cf^*[\widetilde D]$ is nef and
$S_{\gamma_z}=f^{-1}(\widetilde D)$ for $z=(t,cf^*[\widetilde D])$.
Hence \eqref{eq:step} holds if $f(U)\cap\widetilde D\ne\varnothing$.

Consider the deformation $B_{u,v}$ of $S_t$ given by varying $p,q$
and identifying $S_t$ with $B_{p,q}$ by $f$. By completeness at $t$
(see \cite[\S2.1.1]{Gri}), there exist a holomorphic map $(u,v)\mapsto t(u,v)\in T$
and isomorphisms $f_{u,v}\colon S_{t(u,v)}\to B_{u,v}$ depending holomorphically
on $(u,v)$ such that $t(p,q)=t$ and $f_{p,q}=f$. In the bases given by
the rulings and ordered exceptional classes (total transforms), the matrix of $f_{u,v}^*$ is
constant since it is integral and varies continuously. Choose a ball
$W\Subset B\setminus\{p,q\}$ with $\overline W\subset f(U)$, identifying
$B\setminus\{p,q\}$ with its inverse image in $B_{p,q}$. By compactness,
we may assume $\overline W\subset f_{u,v}(U)$.

As in the proof of \eqref{eq:torsion}, choose $p'$ arbitrarily close
to $p$ so that $p'$ has prime order $m$ on a smooth member $C$ of the pencil.
For fixed $p'$, choose $q_k\to q$ as in \Cref{sec:next}. For all large $k$,
$\widetilde D_k$ meets $W\subset f_{p',q_k}(U)$. Thus the curve
$f_{p',q_k}^{-1}(\widetilde D_k)$ meets $U$. By \eqref{eq:move},
$\rho_k\circ f_{p',q_k}$ maps this curve onto the strict transform
of $D$ on $B_{p_k,p'}$. Applying \Cref{sec:twopts} to $(p_k,p')$,
we get $(t(p',q_k),sf_{p',q_k}^*[\widetilde D_k])\in\mathcal Z_{j,U}$
for any $s>0$. Taking $s=c/(km)^2$, by \eqref{eq:newray} and the
constancy of the matrix of $f_{u,v}^*$, we have
\begin{equation}\label{eq:pairs}
 \left(t(p',q_k),\frac{c}{(km)^2}f_{p',q_k}^*[\widetilde D_k]\right)
 \longrightarrow \big(t(p',q),cf_{p',q}^*F\big).
\end{equation}
In particular, $(t(p',q),cf_{p',q}^*F)\in\overline{\mathcal Z_{j,U}}$.
Recall that $F$ and $[\widetilde D]$ have the same coordinates
$([D],-1,0)$. Letting $p'\to p$, we get
$(t,cf^*[\widetilde D])\in\overline{\mathcal Z_{j,U}}$.

Since $\mathcal Z$ is nonempty and locally compact, by Baire's theorem
we can take $z=(t,\eta)\in\bigcap_{j,U}\mathcal Z_{j,U}$. Thus $\eta$
is nef by the first condition in \eqref{eq:step}. By the second one,
$\inf_U V_{\gamma_z}=-\infty$ for all $U\in\mathcal U$.
Applying Baire's theorem on $S_t$ to the open dense sets
$\{V_{\gamma_z}<-j\}$, we get $\overline{S_{\gamma_z}}=S_t$.
Moreover, $S_{\gamma_z}\ne S_t$ since $\eta$ is pseudoeffective.

Choose a positive line bundle $A$ on $S_t$ with $\gamma_z+\kappa_A>0$.
By \Cref{lem:bundle} with $r=n-2$, $\alpha:=\pi^*\eta+2[\tau]$ is big,
and it is nef as $\eta$ is nef and $\tau\ge0$. By \eqref{eq:lift},
$P(\alpha)=\iota(S_{\gamma_z})$ is not closed. In fact, by \eqref{eq:current},
$\iota(S_t)=\overline{P(\alpha)}\subseteq\NB(\alpha)\subseteq
E_{\nK}(\alpha)\subseteq\iota(S_t)$.
\end{proof}

\subsection{Plurisupported classes}\label{sec:plurisupported}
In \cite[Remark~4.3]{Mc}, McCleerey asks whether every plurisupported
$(1,1)$-class can be represented by an effective $\R$-divisor.
We give a negative answer to this question by modifying the construction
in the proof of \Cref{thm:polar}\textup{(ii)}.

Recall that for a closed positive $(1,1)$-current $R=\gamma+\ddc u$
with $\gamma$ smooth and $u\in\PSH(X,\gamma)$, we set
\[
                  \langle R\rangle:=\mathbf1_{\{u>-\infty\}}R .
\]
A $(1,1)$-class is called \emph{plurisupported} if it contains such a current $R$ with
$\langle R\rangle=0$ (see \cite[\S2.1 and Definition~4.1]{Mc}).

Let $z=(t,\eta)\in\mathcal Z$ satisfy \eqref{eq:step} for all $j,U$.
For any closed positive current $R=\gamma_z+\ddc u\in\eta$ with
$u\in\PSH(S_t,\gamma_z)$ and $\sup_{S_t}u=0$, we have $u\le V_{\gamma_z}$.
Moreover, $u$ is smooth off $\operatorname{supp}R$ since $\ddc u=-\gamma_z$
there. Thus
\begin{equation}\label{eq:support}
       S_{\gamma_z}\subseteq\{u=-\infty\}\subseteq\operatorname{supp}R .
\end{equation}
As $S_{\gamma_z}$ is dense, $\operatorname{supp}R=S_t$. In particular,
no effective $\R$-divisor represents $\eta$.

Note that $\langle R\rangle=0$ if and only if the trace measure
$R\wedge\kappa_t$ is carried by $\{u=-\infty\}$. We shall choose $z$
so that this holds for $R=\gamma_z+\ddc V_{\gamma_z}$. For this,
we add to \eqref{eq:step} the condition
\begin{equation}\label{eq:mass}
 \int_{S_t}e^{V(z,\cdot)}R\wedge\kappa_t<1/j
 \qquad\text{for every closed positive current }R\in\eta .
\end{equation}
We claim that the set of $z$ satisfying \eqref{eq:mass} is open
and dense in $\mathcal Z$. Suppose $z_i=(t_i,\eta_i)\to z=(t,\eta)$
and \eqref{eq:mass} fails at $z_i$. Take closed positive currents
$R_i\in\eta_i$ with
\begin{equation}\label{eq:massfailure}
       \int_{S_{t_i}} e^{V(z_i,\cdot)}R_i\wedge\kappa_{t_i}\ge 1/j .
\end{equation}
As the masses $\eta_i\cdot[\kappa_{t_i}]$ are bounded, by passing to
a subsequence we may assume $R_i\to R$ weakly on $M$. By the smooth
convergence of the complex structures and $\kappa_{t_i}$, $R$ is a
closed positive current in $\eta$. Moreover, on $\mathcal Z\times M$ we have
the weak convergence of measures
\begin{equation}\label{eq:tracelimit}
      \delta_{z_i}\otimes(R_i\wedge\kappa_{t_i})\longrightarrow
      \delta_z\otimes(R\wedge\kappa_t).
\end{equation}
By \eqref{eq:massfailure}, \eqref{eq:tracelimit} and the Portmanteau
inequality applied to the bounded upper semicontinuous function $e^V$,
we get
\begin{equation}\label{eq:masslimit}
 \int_{S_t} e^{V(z,\cdot)}R\wedge\kappa_t
 \ge\limsup_i\int_{S_{t_i}} e^{V(z_i,\cdot)}R_i\wedge\kappa_{t_i}
 \ge 1/j .
\end{equation}
Thus \eqref{eq:mass} fails at $z$, which proves the openness.
For $z=(t,cf^*[\widetilde D])$ as in the definition of $\mathcal Z$,
the integral in \eqref{eq:mass} vanishes by \Cref{sec:twopts}, since
$R$ is supported on $f^{-1}(\widetilde D)$, where $V(z,\cdot)=-\infty$.
This proves the density.

By Baire's theorem, take $z$ satisfying \eqref{eq:step} and \eqref{eq:mass}
for all $j,U$. Taking $R:=\gamma_z+\ddc V_{\gamma_z}$ and letting $j\to\infty$
in \eqref{eq:mass}, we get
\begin{equation}\label{eq:masszero}
                 \int_{S_t}e^{V_{\gamma_z}}R\wedge\kappa_t=0 .
\end{equation}
By \eqref{eq:masszero}, $R\wedge\kappa_t$ is carried by $S_{\gamma_z}$,
hence $\langle R\rangle=0$. Thus $\eta$ is plurisupported, while
$\operatorname{supp}R=S_t$ by \eqref{eq:support}.

\section*{Acknowledgments}
The author is supported by the Nankai Zhide Foundation,
the China Postdoctoral Science Foundation (CPSF, Grant Nos.~2025M783109
and~2026T190821), and the Postdoctoral Fellowship Program of CPSF
(Grade~B, Grant No.~GZB20260739).

\section*{AI Use Declaration}

The main idea of this work arose from exploratory discussions with AI.
The author takes full responsibility for the paper, including
the arguments and references.

\end{document}